\documentclass[preprint,12pt,number,nopreprintline]{elsarticle}
\usepackage[T1]{fontenc}
\usepackage{lmodern,amsmath,amssymb,amsthm}
\usepackage[a4paper,textwidth=6.79in,textheight=10.04in,centering,footskip=29pt]{geometry}
\usepackage{microtype}
\usepackage[hidelinks]{hyperref}
\hypersetup{
  pdftitle={Supermonomiality of odd-order M-groups},
  pdfauthor={Zhenzhao Huang, Zijian Hua},
  pdfsubject={Finite group theory and character theory},
  pdfkeywords={Monomial groups, Supermonomial characters, Fitting height, Primitive characters},
  bookmarksnumbered=true
}
\journal{Journal of Algebra}
\setcitestyle{numbers,square,comma}
\newtheorem{theorem}{Theorem}[section]
\newtheorem{lemma}[theorem]{Lemma}
\newtheorem{proposition}[theorem]{Proposition}

\newtheorem*{theorema}{Theorem A}
\newtheorem*{corollaryc}{Corollary C}
\DeclareMathOperator{\Aut}{Aut}
\DeclareMathOperator{\Irr}{Irr}
\DeclareMathOperator{\ord}{ord}
\DeclareMathOperator{\Syl}{Syl}
\DeclareMathOperator{\Hom}{Hom}

\newcommand{\F}{\mathbb F}
\newcommand{\normal}{\mathrel{\lhd}}
\newtheorem*{theoremb}{Theorem B}
\DeclareMathOperator{\Gl}{Gl}
\newcommand{\X}{\mathcal X}

\begin{document}
\begin{frontmatter}

\title{Supermonomiality of odd-order $M$-groups}

\author[ccnu]{Zhenzhao Huang}
\ead{zhenzhaohuang@mails.ccnu.edu.cn}
\author[sxu]{Zijian Hua}
\ead{zijhua@outlook.com}
\address[ccnu]{School of Mathematics and Statistics, Central China Normal University,\\
  152 Luoyu Road, Wuhan 430079, China}
\address[sxu]{School of Mathematical Sciences, Shanxi University,\\
  92 Wucheng Road, Taiyuan 030006, China\vspace{-16pt}}

\begin{abstract}
We confirm a conjecture of Isaacs stating that 
every $M$-group of odd order is a super $M$-group
in the case where the Fitting height is at most $3$,
and construct a counterexample to this conjecture with Fitting height $4$.
\end{abstract}


\end{frontmatter}
\thispagestyle{empty}
\linespread{1.3}\selectfont

\section{Introduction}
All groups considered in this paper are finite, and all characters are defined over complex numbers.
Let $G$ be a group. Recall that an irreducible character $\chi\in\Irr(G)$ 
is \emph{monomial} if it is induced from a linear character of some subgroup of $G$,
and \emph{supermonomial} if every primitive character that induces it is linear. 
An irreducible character is said to be primitive if it cannot be induced from a proper subgroup. 
The group $G$ is called an $M$-group or a super $M$-group if all its irreducible characters are monomial or supermonomial, respectively.

In 1987, Isaacs \cite{arcata} conjectured that every $M$-group of odd order
is a super $M$-group; see also Lewis \cite{lewis}.
In this paper, we confirm this conjecture for $M$-groups with Fitting height at most $3$, and construct a counterexample of Fitting height $4$.

\begin{theorema}
Every $M$-group of odd order with Fitting height at most $3$ is a super $M$-group.
\end{theorema}

The bound on the Fitting height is best possible.
Actually, in a forthcoming paper we will further establish that 
the $M$-group below is a minimal-order counterexample.

\begin{theoremb}
There exists an $M$-group of order $3^{19}7^{49}19^7$ with Fitting height $4$
that is not a super $M$-group.
\end{theoremb}

We now present a simple application of Theorem A.
A well-known conjecture in the theory of $M$-groups states that every normal subgroup of an $M$-group is also an $M$-group.
For the history and recent developments concerning this conjecture,
we refer the reader to \cite{csg,Lewis2006,thesis,extend} and the references cited therein.
Here we mention that by Lewis~\cite[Lemma~2.1]{lewis}, every subnormal subgroup
of a super $M$-group is itself a super $M$-group.
This, combined with Theorem A, yields the following.

\begin{corollaryc}
Let $G$ be an $M$-group of odd order. 
If the Fitting height of $G$ is at most $3$, then every normal subgroup of $G$ is an $M$-group.
\end{corollaryc}

Our notation and terminology are mainly from \cite{isaacs,fgt}.
In Section~\ref{sec:detect} we use weight spaces of induced modules
to relate monomiality to the hyperbolicity of symplectic modules.
In Section~\ref{sec:family} we extend a result of Loukaki on common
stabilizers of irreducible characters. This gives a sufficient condition
for an irreducible character of an $M$-group to be supermonomial,
from which Theorem~A follows. In Section~\ref{sec:example} we construct
an $M$-group of order $3^{19}7^{49}19^7$ with Fitting height $4$,
and exhibit a nonlinear primitive character of a subgroup that
induces irreducibly to this group.

\section{Induction and weight spaces}\label{sec:detect}

In this section and the next, the groups under consideration have odd
order. We write $F=F_1=\mathbf F(G)$ and $F_{i+1}/F_i=\mathbf F(G/F_i)$
for $i\geq1$. We usually identify a character of a factor group with
its inflation.

For a set $\pi$ of primes, write $\X_\pi(G)$ for the set of $\pi$-special
characters of $G$.
By \cite[Theorems~2.2 and 2.9]{csg}, every primitive
$\psi\in\Irr(H)$ factors uniquely as
$\psi=\psi_\pi\psi_{\pi'}$, with $\psi_\pi\in\X_\pi(H)$ and
$\psi_{\pi'}\in\X_{\pi'}(H)$.
It is easy to see that both factors are primitive. We use
$\mathbf{O}_{\pi'}(H)\subseteq\ker\psi_\pi$ and the equivalence of $\pi$-specialness
for a character and its inflation \cite[p.~26]{csg}.

If $H\subseteq G$ and $|G:H|$ is a $\pi'$-number, restriction embeds
$\X_\pi(G)$ in $\X_\pi(H)$ \cite[Theorem~2.10]{csg}.
As $|G|$ is odd, irreducible restrictions preserve $\pi$-specialness.
Let $\eta\in\Irr(H)$ with $\eta^G\in\Irr(G)$. Then $\eta^G\in\X_\pi(G)$
if and only if $\eta\in\X_\pi(H)$ and $|G:H|$ is a $\pi$-number.
This follows from \cite[Corollaries~2.27, 2.28 and Theorem~2.29]{csg}
since the sign character is trivial. In particular, Clifford correspondents
of $\pi$-special characters are $\pi$-special.
See also Isaacs~\cite[Theorems~A--C]{induction}.

For $S$ acting on $N$ and $\theta\in\Irr(N)$, write $S(\theta)$ for
the stabilizer of $\theta$ and $S(\theta,\eta)$ for the stabilizer
of $\eta$ in $S(\theta)$. For a vector, line or subset $u$ we write
$S_u$ for its stabilizer, taken setwise for a subset.

\subsection{Symplectic modules and weight spaces}
Let $V$ be a finite-dimensional $\F_p G$-module. We call $V$
\emph{symplectic} if it is equipped with a nondegenerate $G$-invariant
alternating bilinear form $f$. We write $V_1\perp V_2$ for an
orthogonal direct sum.

For a subspace $V_0$ of $V$ put $V_0^\perp=\{v\in V:f(V_0,v)=0\}$.
We call $V_0$ \emph{isotropic} if $V_0\subseteq V_0^\perp$ and
\emph{self-perpendicular} if $V_0=V_0^\perp$. The module $V$ is
\emph{anisotropic} if its only isotropic $G$-submodule is $0$, and
\emph{hyperbolic} if it has a self-perpendicular $G$-submodule.
For $H\subseteq G$ we use the same form on $V_H$ and consider $H$-submodules.
See Dade and Loukaki~\cite[\S7]{DL} and Loukaki~\cite[\S\S1--2]{hyper}.

The connection with primitivity is easy to see. In a faithful primitive
representation every abelian normal subgroup acts by scalars. Indeed,
otherwise the stabilizer of one of its linear constituents would be a
proper subgroup from which the character is induced. We record what
this implies for a normal $p$-subgroup.

Suppose $G$ acts on a $p$-group $T$ and centralizes $Z=\mathbf{Z}(T)$.
Let $\zeta$ be a faithful linear character of $Z$ and suppose that
every $G$-invariant abelian normal subgroup of $T$ lies in $Z$.
Every characteristic abelian subgroup of $T$ lies in $Z$, so $T/Z$
is elementary abelian by \cite[Lemma~10.36(a)]{csg}. For each prime $p$ fix an identification
of the complex $p$th roots of unity with $(\F_p,+)$, and use it throughout. Since $\zeta$ is faithful,
\cite[Lemma~10.34]{csg} gives the $G$-invariant symplectic form
$f(uZ,vZ)=\zeta([u,v])$ for $u,v\in T$.
For $Z\subseteq B\subseteq T$ we have
$(B/Z)^\perp=\mathbf{C}_T(B)/Z$. Thus $B/Z$ is isotropic if and only if $[B,B]=1$.
As $B\normal T$, the only $G$-invariant isotropic subspace is $0$.
Thus $T/Z$ is anisotropic.

We shall apply this observation to a primitive representation and then
restrict the action on the symplectic module to a single $p'$-element
$x$. The following lemma tells us how to find a self-perpendicular
subspace of $[V,x]$. The fixed space presents no difficulty, since
every subspace of it is $x$-invariant.

Let $B$ be a $p$-subgroup of $\mathrm{GL}(W)$, where $W$ is a complex
vector space. Suppose that $Z=\mathbf Z(B)$ acts by scalars and that
$V=B/Z$ is symplectic over $\F_p$ with the commutator form just
described. For a subgroup $E$ of $B$ and a linear character $\lambda$
of $E$, the $\lambda$-\emph{weight space} in $W$ is
\[
 U=\{w\in W:ew=\lambda(e)w\text{ for all }e\in E\}.
\]

\begin{lemma}\label{lem:weightspace}
Let $x\in\mathrm{GL}(W)$ be a $p'$-element normalizing $B$ and $E$.
If $U\ne0$ and $x$ acts by scalars on $U$, then $[V,x]$ is hyperbolic
as an $\F_p\langle x\rangle$-module.
\end{lemma}
\begin{proof}
Put $V_0=EZ/Z$. Since $E'\subseteq Z$ fixes $U$ pointwise and $Z$
acts by scalars on $W$, we have $E'=1$. Thus $V_0$ is isotropic.
Put $C=\mathbf C_B(E)$, so that $C/Z=V_0^\perp$. Each element of $C$
preserves $U$. Since $x$ acts by scalars on $U$, the group $[C,x]$
fixes $U$ pointwise. It follows that $[[C,x],C]$ also fixes $U$
pointwise. This last group lies in $Z$ and hence is trivial. Thus
\[
 [V_0^\perp,x]\subseteq(V_0^\perp)^\perp=V_0.
\]
By coprime action $V=\mathbf C_V(x)\perp[V,x]$ and
$V_0=\mathbf C_{V_0}(x)\oplus[V_0,x]$. In $[V,x]$
the perpendicular of $V_0\cap[V,x]$ is therefore
$V_0^\perp\cap[V,x]=[V_0^\perp,x]$. It lies in $V_0\cap[V,x]$,
and the reverse inclusion follows from isotropy.
\end{proof}

\subsection{Monomial characters and a common constituent}
How do we obtain a weight space on which $x$ acts by scalars?
A monomial representation gives us lines permuted by the group.
The next lemma allows us to use one of these lines even when the
weight space we seek belongs to a different representation.

\begin{lemma}\label{lem:lines}
Let a $p'$-element $x$ act on a $p$-group $D$, and let $W$ and $W'$
be complex $D\rtimes\langle x\rangle$-modules. Suppose that $W$ is a
direct sum of lines permuted by $D\rtimes\langle x\rangle$ and that
\[
 0\ne\Hom_{\mathbb C D}(W,W')=\Hom_{\mathbb C[D\rtimes\langle x\rangle]}(W,W').
\]
Then some $x$-invariant line $\ell$ in this decomposition affords a
character of $D_\ell$ whose weight space in $W'$ is nonzero.
Moreover, $x$ acts by scalars on this whole weight space.
\end{lemma}
\begin{proof}
The spans of the $D$-orbits of lines give a direct sum decomposition of
$W$ as a $D$-module. Choose an orbit whose span admits a nonzero
$D$-map to $W'$, and extend the map by zero on the other summands.
Since the map commutes with $x$, the chosen orbit is $x$-invariant.
By coprime action it contains an $x$-invariant line $\ell=\mathbb C v$
\cite[Lemma~3.24]{fgt}.

The span of the orbit is induced from the $D_\ell$-module $\ell$.
By reciprocity, as $f$ runs over the $D$-maps from $W$ to $W'$,
the vectors $f(v)$ fill the entire weight space for the character
of $D_\ell$ on $\ell$. If $xv=cv$, then $xf(v)=f(xv)=cf(v)$,
as required.
\end{proof}

We explain why the two spaces of maps coincide in our application.
Let $P$ be a normal $p$-subgroup of $X$ and let $W$ afford a character
in $\X_p(X)$. On the inverse image of $\mathbf O_{p'}(X/P)$ the
irreducible constituents are $p$-special. They are therefore canonical
extensions of their restrictions to $P$ by \cite[Theorem~2.4(b)]{csg}.
In particular, if $xP\in\mathbf O_{p'}(X/P)$, then $x$ fixes every
constituent on $P$. On $P\langle x\rangle$ we still have canonical
extensions, by restriction across a $p'$-index.

Now suppose that $W'$ affords a $p$-special character of a possibly
different group $Y$ containing $P\langle x\rangle$, with $P\normal Y$
and $xP\in\mathbf O_{p'}(Y/P)$. On both sides each common constituent
on $P$ has the same canonical extension to $P\langle x\rangle$.
Schur's lemma gives
\begin{equation}\label{eq:end}
 \Hom_{\mathbb C P}(W,W')=\Hom_{\mathbb C P\langle x\rangle}(W,W').
\end{equation}
Thus we need only arrange that the two restrictions to $P$ have a
common constituent.

We now show how to obtain the monomial character in this comparison.
There is a further requirement. The group on which we obtain it must
contain the image of a prescribed element $x$. This accounts for the
use of a class function supported on the coset $Kx$ in the proof.

For the next lemma, let $R\subseteq N$ be normal subgroups of $G$,
where $R$ is a $p'$-group and $N/R$ is a $p$-group.
Fix $\theta\in\Irr(R)$ and put $X=G(\theta)$, $K=N(\theta)$ and $P=K/R$.
Let $x\in X$ be a $p'$-element and let $\alpha\in\Irr(P)$ be $x$-invariant.
Put $\phi=\widehat\theta\alpha$, where $\widehat\theta$ is the canonical
extension of $\theta$ to $K$ and $\alpha$ is inflated to $K$.

\begin{lemma}\label{lem:coset}
Suppose that $\theta$ has an extension to $R\langle x\rangle$ fixed by
the stabilizer of $Rx$ under conjugation by $X$, and that every member
of $\Irr(G\vert\phi)$ is monomial.
Then $\alpha$ lies under a monomial character $\delta\in\X_p(Y)$
for some subgroup $Y$ of $X/R$ containing $P$ and $Rx$.
\end{lemma}
\begin{proof}
In the terminology of \cite[pp.~18--19]{csg}, the extension hypothesis
says that $Rx$ is $\theta$-good in $X/R$.
Put $L=K\langle x\rangle$. Since $K\cap R\langle x\rangle=R$
and $x$ fixes $\widehat\theta$, \cite[Lemma~2.11(a)]{csg} gives
a unique extension of $\widehat\theta$ to $L$ agreeing with the
given extension of $\theta$ on $R\langle x\rangle$.
Multiply by the canonical extension of $\alpha$ to $L/R$, inflated to $L$,
to obtain an extension $\widehat\phi$ of $\phi$.
The stabilizer of $Kx$ in $X(\phi)$ fixes $\widehat\phi$.
Indeed, modulo $R$ adjust by $P$ to fix $Rx$ by complement conjugacy.
Then the two factors are fixed by uniqueness.

Write $\mathbf1_{Kx}$ for the indicator function of $Kx$ on $L$.
With $\nu$ inflated to $L$ in $\widehat\phi\nu$,
\[
 f=\widehat\phi\,\mathbf1_{Kx}
   =\frac1{|L:K|}\sum_{\nu\in\Irr(L/K)}
        \overline{\nu(Kx)}\,\widehat\phi\nu\ne0 .
\]
The characters $\widehat\phi\nu$ are distinct by Gallagher's theorem,
so $[f,f]=1/|L:K|$. In Mackey's formula for $[f^X,f^X]$ only elements stabilizing $Kx$
contribute. They normalize $L$, giving zero if they move $\phi$
and $[f,f]$ otherwise. In particular, the contribution of the identity
cannot be cancelled. Choose $\xi\in\Irr(X)$ with $[\xi,f^X]\ne0$.
It lies over $\phi$, so $\xi^G\in\Irr(G)$ by Clifford correspondence.

Choose a character pair $(B,\mu)$ in $G$ with $\mu(1)=1$ and $\mu^G=\xi^G$.
Put $\bar\mu_p(bR)=\mu_p(b)$ for $b\in B$, since $B\cap R\subseteq\ker\mu_p$.
Inflating $\bar\mu_p$ to $BR$ gives
$\mu^{BR}=\bar\mu_p(\mu_{p'})^{BR}\in\Irr(BR)$.
Thus $(\mu_{p'})^{BR}$ is irreducible and $p'$-special since
$p\nmid|BR:B|$. Conjugate so that it lies over $\theta$.
Let $\eta$ be its Clifford correspondent on $T=(BR)(\theta)$ and put
$\lambda=(\bar\mu_p)_{T/R}$. Inflate $\lambda$ to $T$ in the product
$\tau=\lambda\eta$. Then $\xi=\tau^X$ since both characters lie over
$\theta$ and induce $\mu^G$.

We now use the support of $f$. Since $[\tau^X,f^X]\ne0$, Mackey's
formula gives, after conjugation in $X$,
$[\tau_{T\cap L},f_{T\cap L}]\ne0$. Thus $T$ meets $Kx$, so $x\in TK$. Also, some term in the sum
for $f$ has nonzero inner product with $\tau_{T\cap L}$ on $T\cap L$.
Restricting further to $I=T\cap K\normal T$ gives $[\tau_I,\phi_I]>0$.
Since $\eta$ is $p'$-special and $I/R$
is a $p$-group, \cite[Theorem~2.4(b)]{csg} gives
$\eta_I=e\widehat\theta_I$ for some positive integer $e$. Now $T$ fixes $\widehat\theta$, so
\cite[Lemma~2.11(a)]{csg} applied to $TK$ gives an extension
$\widehat\eta$ of $\eta$ to $TK$. Put $Y=TK/R$ and $\delta=\lambda^Y$.
With $\delta$ inflated to $TK$, the tensor identity gives
$\tau^{TK}=\delta\widehat\eta\in\Irr(TK)$ and $(\tau^{TK})^X=\xi$.
Thus $\delta$ is monomial and lies in $\X_p(Y)$ since
$\lambda\in\X_p(T/R)$ and $|Y:T/R|$ is a $p$-power.
Gallagher's theorem and Mackey's formula now give
$0<[\lambda_{I/R},\alpha_{I/R}]=[\delta_P,\alpha]$.
\end{proof}

\section{A common stabilizer and the proof of Theorem A}\label{sec:family}

In Lemma~\ref{lem:coset} the group $K$ is the stabilizer in $N$ of
one character $\theta$. In proving Theorem~A we shall have instead
the intersection of the stabilizers of several characters. Any one of
these stabilizers may be too large. Can we find a single character
whose stabilizer is precisely the intersection?

We need more. For a given $p'$-element $x$, the character must be
$x$-invariant and must have the extension required in
Lemma~\ref{lem:coset}. The group on which we choose it will be
nilpotent, so we can work with one Sylow subgroup at a time.

\subsection{A fixed vector and a character with trivial stabilizer}

Let $p,q$ be distinct odd primes and let a $p'$-group $R=R_q\times Z$
act on a $p$-group $P$, where $R_q$ is a $q$-group and $Z$ is a
cyclic $q'$-group. With $Z=1$ the next two results reduce to
Loukaki's Lemma~4.3 and Proposition~4.16 in \cite{thesis}
(Theorem~5.1 and Proposition~5.8 in \cite{extend}), on factoring
out $\mathbf{C}_P(W)$ in the first.

We shall multiply an irreducible character of a $q$-group by a linear
character of its Frattini quotient. Finding the latter amounts to
choosing an $R$-fixed vector $w$ in a module $W$. Every such $w$
is fixed by $\mathbf C_P(\mathbf C_W(Z))$. The point of the next
theorem is that we can attain this lower bound for $P_w$.

\begin{theorem}\label{lem:vector}
For every finite $\F_q[P\rtimes R]$-module $W$ there is a vector
$w\in \mathbf{C}_W(R)$ with $P_w=K=\mathbf{C}_P(\mathbf{C}_W(Z))$.
\end{theorem}
\begin{proof}
Induct on $|P|$, then on $\dim W$. We can factor out $\mathbf C_P(W)$,
and if $K=P$ we take $w=0$. Assume then that $P$ acts faithfully and
$K<P$. If $W_P$ is not homogeneous, take one homogeneous component $W_1$ in each
$R$-orbit. Its stabilizer $R_{W_1}$ is the product of its intersections
with $R_q$ and $Z$. By induction take $v\in \mathbf{C}_{W_1}(R_{W_1})$ with
$P_v=\mathbf{C}_P(\mathbf{C}_{W_1}(Z\cap R_{W_1}))$. Sum its translates, one per component,
and add over the orbits. This works since the projection of $\mathbf{C}_W(Z)$
on $W_1$ is $\mathbf{C}_{W_1}(Z\cap R_{W_1})$, by summing translates under $Z$.

Thus $W_P$ is faithful and homogeneous. Since $R_q$ acts on $\mathbf{C}_W(Z)\ne0$,
we have $\mathbf{C}_W(R)\ne0$. For $0\ne v\in \mathbf{C}_W(R)$ we have
$P_v\cap \mathbf{Z}(P)=1$, since the $P$-span of $v$ is faithful.
If every $R$-invariant abelian normal subgroup of $P$ is central,
then $P/\mathbf{Z}(P)$ is abelian by \cite[Lemma~10.36(a)]{csg}.
Thus $P_v'=1$, so $P_v\mathbf{Z}(P)$ is abelian, normal
and $R$-invariant. Hence $P_v=1$.

Choose a noncentral $R$-invariant abelian normal subgroup $T$ of $P$.
In each case we specify an $R$-invariant $M<P$. By induction take
$v\in \mathbf{C}_W(R)$ with $M_v=M\cap K$. We may take $v\ne0$, since
for $M\subseteq K$ any nonzero fixed vector works. It suffices to find
$u\in \mathbf{C}_W(R)$ with $P_u=M_v$.

Suppose first that $W_T$ is not homogeneous. Let $H$ be the stabilizer in $P$
of one homogeneous component. Since $P$ acts transitively on them,
$M=H\boldsymbol{\Phi}(P)<P$ is normal and $R$-invariant. Write $v=\sum_i v_i$, where $v_i$ is the projection on the sum of
the components in the $i$th $M$-orbit. The $M$-orbits are permuted
regularly by $P/M$. Choose $v_j\ne0$
and put $\mathcal O=(P\rtimes R)v_j$. As in \cite[proof of Theorem~5.1, (5.2b)]{extend},
change the sign of $v_i$ precisely
when $i\notin Rj$ and $v_i\in\mathcal O$. The resulting $u=\sum_i u_i$
is fixed by $R$ and $M_u=M_v$. Since $\mathcal O\cap(-\mathcal O)$
is empty by odd order, $Rj=\{i\mid u_i\in\mathcal O\}$. Thus $P_u$
stabilizes a set of $p'$-size and fixes an index, so $P_u\subseteq M$.

Otherwise the image $k$ of $\F_q T$ is a field. Let $M$ be the
kernel of the action of $P$ on $k$, proper since $T$ is noncentral.
As $\Aut(k)$ is cyclic and $R$ is a $p'$-group, $P/M$ acts faithfully
on $k_0=\mathbf{C}_k(R)$. If $P_v\subseteq M$ we are done. Otherwise take $u=cv$
with $\langle c\rangle=k_0^\times$. Then $u\in \mathbf{C}_W(R)$ and $M_u=M_v$.
If $P_u\nsubseteq M$, cyclicity gives $x\in P_v$ and $mx\in P_u$ with
$m\in M$ and $xM$ of order $p$. Thus $mv=(c/x(c))v$. For $a=|\mathbf{C}_{k_0}(x)|$ we have
$o(c/x(c))=(a^p-1)/(a-1)>p$.
This order must be a power of $p$. But divisibility by $p$ forces
$a\equiv1\pmod p$, whence $\sum_{i=0}^{p-1}a^i\equiv p\pmod{p^2}$.
\end{proof}

We now pass from vectors to characters. The vector in
Theorem~\ref{lem:vector} can have a nontrivial stabilizer $K$. We
first find a character with trivial stabilizer in $K$ by working in
a smaller $q$-group. We then use the vector to deal with the elements
of $P$ outside $K$. To pass between the two $q$-groups we use the
following properties of the Glauberman correspondence.

For a group $J$ acting coprimely on a $q$-group $Q$, the Glauberman
correspondence $\Gl_J\colon\Irr_J(Q)\to\Irr(\mathbf{C}_Q(J))$ is equivariant
\cite[Theorem~13.1]{isaacs}. For $\beta,w\in\Irr_J(Q)$ with $w$ linear,
$\Gl_J(\beta w)=\Gl_J(\beta)w_{\mathbf{C}_Q(J)}$
by the multiplicity criterion and transitivity \cite[Theorems~6.1 and 6.2]{csg}.
If $L\normal Q$ is $J$-invariant and $\xi\in\Irr_J(L)$, then
$\beta$ lies over $\xi$ if and only if $\Gl_J(\beta)$ lies over
$\Gl_J(\xi)$, by \cite[Theorem~13.29]{isaacs}.

\begin{proposition}\label{lem:family}
Suppose $P\rtimes R$ acts on a $q$-group $Q$. If $Z$-fixed
$\beta_i\in\Irr(Q)$ have $\bigcap_i P(\beta_i)=1$, there exists
an $R$-fixed $\beta\in\Irr(Q)$ such that, for $C=\mathbf{C}_Q(Z)$,
\begin{equation}\label{eq:family}
 P(\beta)=1,\qquad \Gl_Z(\beta)(1)=1,\qquad
 C\cap \mathbf{C}_Q(P)\subseteq\ker\Gl_Z(\beta).
\end{equation}
\end{proposition}
\begin{proof}
Induct on $|Q|$. Put $V=Q/\boldsymbol{\Phi}(Q)$. View $\Irr(V)$ as the $\F_q$-dual of $V$ and write
$W=[\Irr(V),P]$ additively. For $w\in W$, the product $\beta w$ denotes
the twist of $\beta\in\Irr(Q)$ by $w$ inflated to $Q$.
Let $K=\mathbf{C}_P(\mathbf{C}_W(Z))$. We first find an $R$-fixed
$\beta_0$ satisfying \eqref{eq:family} with $K$ in place of $P$.

If $K=1$, take $\beta_0=1_Q$. Otherwise $P$ acts faithfully on $V$
by the hypothesis and the basis theorem. Since $K$ fixes every
$Z$-fixed functional on $V$, the summand $[V,K]$ in
$V=\mathbf{C}_V(K)\oplus[V,K]$ has no nonzero $Z$-fixed functional, hence
no nonzero $Z$-fixed vector. Thus
$\mathbf{C}_V(Z)\subseteq\mathbf{C}_V(K)<V$ and $Q_1=C\boldsymbol{\Phi}(Q)<Q$.
Here $Q_1$ is the inverse image of $\mathbf{C}_V(Z)$ and is $KR$-invariant.

Each $Z$-fixed $\beta'\in\Irr(Q)$ has a $Z$-fixed constituent $\xi$
on $Q_1$ by coprime action. Since $C\subseteq Q_1$, we have
$\Gl_Z(\xi)=\Gl_Z(\beta')$. Thus $\xi$ is unique and the map is
bijective. It preserves $K$-stabilizers. Indeed, for every $Z$-stable
$B\subseteq K$ it maps $BZ$-fixed characters to $BZ$-fixed characters
by coprime action on constituents. The two sets have the same size
by Glauberman, since $\mathbf{C}_Q(BZ)=\mathbf{C}_{Q_1}(BZ)$. Apply this to the two
stabilizers. Hence induction on $Q_1$ with $K,R$, followed by the
inverse bijection, gives $\beta_0$ by $R$-equivariance.

We have dealt with $K$. To see which elements of $P$ can still fix
a twist of $\beta_0$, we consider all the twists at once.

Put $\Omega=\beta_0W$, let $I$ be its setwise stabilizer in $P$ and put
$W_0=\{w\in W:\beta_0w=\beta_0\}$.
Then $I$ is $R$-invariant and $W_0$ is $IR$-invariant. We have
$\mathbf{C}_{W_0}(Z)=0$, since for $w\in \mathbf{C}_{W_0}(Z)$,
$\Gl_Z(\beta_0)=\Gl_Z(\beta_0 w)=\Gl_Z(\beta_0)w_C$.
As $\Gl_Z(\beta_0)$ is linear, $w_C=1_C$, whence $w=1_Q$ by $Q=C[Q,Z]$.

The action of $I$ on the $[W,I]$-orbits in $\Omega$ is by translations
of $W/(W_0+[W,I])$, hence trivial. Thus $\beta_0[W,I]$ is $I$-stable
and has an $I$-fixed point by coprime action. It is unique since
$[W,I]/([W,I]\cap W_0)$ has no nonzero $I$-fixed vector.
Hence $R$ fixes this point $\beta_1=\beta_0v$. The coset $v+W_0$
has a unique $Z$-fixed representative by coprime action, so we may
take $v\in \mathbf{C}_W(R)$. Thus $I\cap K\subseteq K(\beta_0)=1$.

Choose $w\in \mathbf{C}_W(R)$ with $P_w=K$ by Theorem~\ref{lem:vector}.
Put $\beta=\beta_1w$. Then $A=P(\beta)\subseteq I$ fixes $w+W_0$, and
$Z$ normalizes $A$. By coprime action this coset has an $AZ$-fixed
member, necessarily $w$. Thus $A\subseteq I\cap K=1$. Finally $W$ is
trivial on $\mathbf{C}_Q(P)$, so $\Gl_Z(\beta)=\Gl_Z(\beta_0)(v+w)_C$ gives \eqref{eq:family}.
\end{proof}

\subsection{The common stabilizer and the extension}
We return to an arbitrary common stabilizer. If $S$ is its intersection
with a Sylow $p$-subgroup $A$ of $N$, the normalizer condition for
$p$-groups allows us to work with $\mathbf N_A(S)/S$ acting on
$\mathbf C_Q(S)$. Here the common stabilizer is trivial.
The first assertion of \eqref{eq:family} will give the required
stabilizer. The other two will allow us to extend the character.

Write $x_q$ and $x_{q'}$ for the $q$-part and the $q'$-part of $x$.
The characters with which we start need only be fixed by $x_{q'}$.
The one we obtain will be fixed by $x$ itself.

\begin{proposition}\label{prop:regular}
Let $Q\subseteq N$ be normal subgroups of $G$, with $Q$ a $q$-group and $N/Q$
a $p$-group. Let $x\in G$ be a $p'$-element normalizing the common
stabilizer in $N$ of $x_{q'}$-fixed $\beta_i\in\Irr(Q)$. Then
this stabilizer is $N(\beta)$ for an $x$-fixed $\beta\in\Irr(Q)$
extending to the stabilizer of $Qx$ in $G(\beta)$.
\end{proposition}
\begin{proof}
We adapt Loukaki's proof of Theorem~4.17 in \cite{thesis}
(Theorem~D in \cite{extend}).
Write $N=Q\rtimes A$. By conjugacy of complements replace $x$ in
$Qx$ so that it normalizes $A$. The new $x$ is still a $p'$-element,
and the actions of $x$ and $x_{q'}$ on $\Irr(Q)$ are unchanged.
Write $x=yz$, where $z=x_{q'}$ and $y=x_q$.
Put
$S=\bigcap_i A(\beta_i)$ and
$B=\mathbf{N}_G(A)\cap\mathbf{N}_G(S)\cap\mathbf{C}_G(z)$.
Since $x$ normalizes $QS$ and $A$, it normalizes $S=A\cap QS$.
On $Q_0=\mathbf{C}_Q(S)$ take
$P=\mathbf{N}_A(S)/S$ and $R=\langle x\rangle=\langle y\rangle\times\langle z\rangle\subseteq B$. The $\Gl_S(\beta_i)$ are $z$-fixed
with trivial common stabilizer in $P$. Apply Proposition~\ref{lem:family}
and let $\beta\in\Irr(Q)$ correspond under $\Gl_S$ to the resulting character.
Then $R$ fixes $\beta$ and $\mathbf{N}_{A(\beta)}(S)=S$, so $A(\beta)=S$
by the normalizer condition. Hence $N(\beta)=QS$.

It remains to extend $\beta$. Put $J=S\langle z\rangle$,
$C=\mathbf{C}_Q(J)$ and $E=JB(\beta)$.
By transitivity and \eqref{eq:family}, $\lambda=\Gl_J(\beta)$
is linear and $C\cap \mathbf{C}_Q(\mathbf{N}_A(S))\subseteq\ker\lambda$.
As $E$ normalizes $J$ and $A$ and fixes $\beta$, it fixes
$\lambda$ and $[Q\cap E,A]\subseteq Q\cap A=1$. Hence
$C\cap E\subseteq\ker\lambda$, and $ce\mapsto\lambda(c)$ extends
$\lambda$ to $CE$. Now $QJ\normal QE$ and $\mathbf{N}_{QE}(J)=CE$.
The Dade--Puig isomorphism
$(QE,Q,\beta)\cong(CE,C,\lambda)$
preserves relative degrees \cite[proof of Theorem~2.3]{NS}.
Thus $\beta$ extends to $QE$.

Let $T$ stabilize $Qx$ in $G(\beta)$. It normalizes
$N\langle z\rangle=Q\rtimes A\langle z\rangle$, so
$T=Q\mathbf{N}_T(A\langle z\rangle)$ by conjugacy of complements.
As $A=\mathbf{O}_p(A\langle z\rangle)$,
$A\langle z\rangle\cap Qz=\{z\}$ and $S=A\cap N(\beta)$, we have
$\mathbf{N}_T(A\langle z\rangle)\subseteq B(\beta)$. Thus $T\subseteq QE$,
and restricting the extension to $T$ completes the proof.
\end{proof}

\subsection{Proof of Theorem A}
We can now give a condition on a single irreducible character.
Recall that a group is $p$-nilpotent if it has a normal Hall
$p'$-subgroup. If the Sylow $p$-subgroups of $G$ are abelian,
the $p$-special factor of any primitive inducing character is linear,
since it restricts irreducibly to a Sylow $p$-subgroup of its group.
This explains the qualification on $p$ in the following result.

\begin{theorem}\label{thm:criterion}
Let $G$ be an $M$-group of odd order and $\chi\in\Irr(G)$. Suppose that
$G/F_2$ is $p$-nilpotent for every prime $p\mid\chi(1)$ for which
the Sylow $p$-subgroups of $G$ are nonabelian. Then $\chi$ is supermonomial.
\end{theorem}
\begin{proof}
Let $(H,\psi)$ be any character pair in $G$ with $\psi$ primitive
and $\psi^G=\chi$. Suppose $p\mid\psi(1)$. Since $\psi_p$ restricts irreducibly to a Sylow
$p$-subgroup of $H$, the Sylow $p$-subgroups of $G$ are nonabelian.
Thus $G/F_2$ is $p$-nilpotent. Put $R=\mathbf{O}_{p'}(F)$ and
$N/F=\mathbf{O}_p(F_2/F)$. Then $N/R$ is a $p$-group.
Since $F_2/N$ is a $p'$-group, $G/N$ is $p$-nilpotent.

We first obtain a $p$-special character by inducing the factor $\psi_p$
in a section of $G$. Since $H\cap R\subseteq\ker\psi_p$, put
$T=HR/R$ and $\sigma(hR)=\psi_p(h)$.
Then $\sigma\in\X_p(T)$ is primitive. Inflating $\sigma$ to $HR$ gives
$\psi^{HR}=\sigma\tau\in\Irr(HR)$, where $\tau=(\psi_{p'})^{HR}$ lies in
$\X_{p'}(HR)$
since $p\nmid|HR:H|$. Choose a constituent $\theta$ of $\tau_R$.

To induce $\sigma$ we need a subgroup of $N/R$ normalized by $T$.
Although $H$ need not normalize $N(\theta)$, it permutes the
stabilizers of the $H$-conjugates of $\theta$. Put
\[
 K=\bigcap_{h\in H}N(\theta^h),\qquad P=K/R,\qquad X=PT=HK/R.
\]
The $H$-orbit of $\theta$ has size dividing the $p'$-number $\tau(1)$.
The normal $p$-subgroup $(H\cap N)R/R$ of $T$ has orbits of equal
size on this set, and hence fixes every member. Thus $H\cap N\subseteq K$
and $X/P\cong HN/N$.

Let $\widehat\theta$ extend $\theta$ canonically to $K$.
Since $K\normal HK$, we have $I=HR\cap K\normal HR$. Now $I/R$
is a $p$-group, so $\widehat\theta_I$ is the unique $p'$-special
character of $I$ over $\theta$ by \cite[Theorem~2.4(b)]{csg}. Hence
$[\tau_I,\widehat\theta_I]>0$. Uniqueness also gives
$(HR)(\widehat\theta_I)=(HR)(\theta)=(HR)(\widehat\theta)$. Thus
\cite[Lemma~2.11(a)]{csg} gives an extension $\widehat\tau$ of $\tau$
to $HK$. With $\sigma^X$ inflated to $HK$, the tensor identity gives
$\psi^{HK}=\sigma^X\widehat\tau\in\Irr(HK)$.
It follows that $\gamma=\sigma^X$ is irreducible and, since $|X:T|$
is a $p$-power, $\gamma\in\X_p(X)$.

We cannot simply assume that $\gamma$ is monomial, since $X$ is a
section of $G$. Fix a $p'$-element $x$ of $H$. In view of
\eqref{eq:end}, it will suffice to find a monomial $p$-special
character $\delta$ of a subgroup $Y$ of $G/R$ with $P\normal Y$,
$Y\cap(N/R)=P$ and $Rx\in Y$, such that $\delta_P$ and $\gamma_P$
have a common constituent. We may choose
$\delta$ separately for each $x$.

To use Lemma~\ref{lem:coset} we claim that $K=N(\theta_0)$ for an
$x$-fixed $\theta_0\in\Irr(R)$ extending to the stabilizer of $Rx$
in $G(\theta_0)$. We shall construct $\theta_0$ one factor at a time.

Fix a prime $q\mid |R|$ and let $\beta$ run over the $H$-conjugates of
a constituent $\beta_q$ of $\theta_Q$, where $Q=\mathbf{O}_q(R)$. Then $H\cap F_2\subseteq \mathbf{N}_H(N(\beta))$.
Indeed its $p$-elements lie in $H\cap N\subseteq K\subseteq N(\beta)$, and its
$p'$-elements centralize $N/F$ with $F\subseteq N(\beta)$.

We want to replace $\beta$ by an $x_{q'}$-fixed conjugate without
changing $N(\beta)$. To do this we first show that the length of
the $H$-orbit of $\beta$ is a power of $q$.

Now $(\psi^{HR})_Q=|HR:HQ|(\psi^{HQ})_Q$ since $HR=HQ\,\mathbf{O}_{q'}(R)$.
Since $H\cap Q\subseteq\ker\psi_{q'}$, inflate $\psi_{q'}$ from
$H/(H\cap Q)\cong HQ/Q$ to $HQ$. The tensor identity gives
$\psi^{HQ}(hu)=\psi_q^{HQ}(hu)\psi_{q'}(h)$ for $h\in H$, $u\in Q$.
Hence $\psi_q^{HQ}$ is irreducible and lies over $\beta$.
It is $q$-special by \cite[Corollary~2.28]{csg}. Thus
$|H:H(\beta)|=q^a\mid(\psi^{HR})(1)\mid\chi(1)$.
Here we use the hypothesis of the theorem a second time.
If $a>0$, a Sylow $q$-subgroup of $H$ moves $\beta$, so the Sylow
$q$-subgroups of $G$ are nonabelian. Thus $G/F_2$ is $q$-nilpotent and
the image of $H(\beta)$, having $q$-power index in $H/(H\cap F_2)$,
contains the normal Hall $q'$-subgroup of this quotient. In either case
$x_{q'}\in H(\beta)(H\cap F_2)\subseteq \mathbf{N}_H(N(\beta))$.
Since $H(\beta)$ has $q$-power index in this normalizer, it contains
a Hall $q'$-subgroup of the normalizer. Hall conjugacy gives $h$ there with
$x_{q'}\in H(\beta^h)$ and $N(\beta^h)=N(\beta)$.

The $x_{q'}$-fixed conjugates thus have the same common stabilizer,
normalized by $x$. Apply Proposition~\ref{prop:regular} in $G/\mathbf{O}_{q'}(R)$
with $Q\cong R/\mathbf{O}_{q'}(R)$ via $u\mapsto u\mathbf{O}_{q'}(R)$.
Inflate the resulting character $\eta_q$ to $R$ and its extension to the
preimage of the stabilizer. Put $\theta_0=\prod_q\eta_q$. Then
$N(\theta_0)=\bigcap_q\bigcap_{h\in H}N(\beta_q^h)=K$.
As each $Q$ is normal, $G(\theta_0)$ fixes each factor.
The stabilizer of $Rx$ in $G(\theta_0)$ therefore maps into the
corresponding stabilizer in every quotient. Restrict the inflated
extensions to this subgroup and multiply, proving the claim.

We now have the single character needed in Lemma~\ref{lem:coset}.
Since $G/N$ is $p$-nilpotent and $X/P\cong HN/N$, the image of $Rx$
in $X/P$ belongs to $\mathbf O_{p'}(X/P)$. Thus $Rx$ fixes every
constituent $\alpha$ of $\gamma_P$ by the observation preceding
\eqref{eq:end}. Choose one such $\alpha$. Applying
Lemma~\ref{lem:coset} to $\theta_0$ and $\alpha$, with the extension
restricted to $R\langle x\rangle$, gives a monomial
$\delta\in\X_p(Y)$ with $[\delta_P,\gamma_P]>0$. Since
$P\subseteq Y\subseteq G(\theta_0)/R$ and $N(\theta_0)=K$,
we have $Y\cap(N/R)=P$. Thus $Y/P$ also embeds in $G/N$, so the
image of $Rx$ belongs to
$\mathbf O_{p'}(Y/P)$.

Let $W_\sigma$ and $W_\delta$ afford $\sigma$ and $\delta$,
respectively. We want to pass from the induced module $W_\sigma^X$
back to $W_\sigma$. Put $D=P\cap T$. Since $X=PT$, Mackey's formula
gives $(W_\sigma^X)_P\cong((W_\sigma)_D)^P$. By \eqref{eq:end}
and reciprocity we have
\begin{equation}\label{eq:hom}
 0\ne\Hom_{\mathbb C P\langle Rx\rangle}(W_\delta,W_\sigma^X)
 =\Hom_{\mathbb C P}(W_\delta,W_\sigma^X)
 \cong\Hom_{\mathbb C D}(W_\delta,W_\sigma).
\end{equation}
The isomorphism in \eqref{eq:hom} is given by projection onto the identity coset
in $W_\sigma^X$. Since $Rx\in T$, this projection commutes with $Rx$.
Thus $Rx$ fixes every $D$-map from $W_\delta$ to $W_\sigma$. As
$\delta$ is monomial, $W_\delta$ is a direct sum of lines permuted
by $Y$ \cite[Theorems~5.8 and 5.9]{isaacs}. By Lemma~\ref{lem:lines}
there is an $x$-invariant line $\ell$ such that $x$ acts by scalars
on the corresponding nonzero $D_\ell$-weight space in $W_\sigma$.
Here $x$ acts through $Rx$.

We have obtained the scalar action required in Lemma~\ref{lem:weightspace}.
We finish by applying primitivity.
Put $\bar T=T/\ker\sigma$, with $\bar\sigma\in\Irr(\bar T)$ inflating to $\sigma$.
Since $\mathbf{O}_{p'}(\bar T)\subseteq\ker\bar\sigma=1$, we have $B=\mathbf{F}(\bar T)=\mathbf{O}_p(\bar T)$.
By primitivity every abelian normal subgroup of $\bar T$ acts by
scalars on $W_\sigma$, viewed as a faithful $\mathbb C\bar T$-module. Thus $V=B/\mathbf{Z}(B)$ is an anisotropic symplectic
$\F_p T$-module, with $T$ acting through $\bar T$.
Since $D\normal T$ is a $p$-group, its image in $\bar T$ lies in $B$.
The character of $D_\ell$ on $\ell$ is trivial on $D_\ell\cap\ker\sigma$,
as its weight space in $W_\sigma$ is nonzero. Thus we can apply
Lemma~\ref{lem:weightspace} with $E$ the image of $D_\ell$ in $B$.

It follows that $[V,x]$ is hyperbolic on $\langle x\rangle$.
The same holds for $\mathbf C_V(x)$, since its form is nondegenerate
and $x$ acts trivially. Hence $V=\mathbf C_V(x)\perp[V,x]$ is
hyperbolic on $\langle x\rangle$. Every $p'$-element of $T$ lifts to
a $p'$-element of $H$, since $H\cap R$ is a $p'$-group. As $x$ was
arbitrary, Loukaki~\cite[Theorem~A]{hyper} gives hyperbolicity on a
Hall $p'$-subgroup of $T$, and Dade's theorem~\cite[Theorem~3.2]{dade}
gives hyperbolicity on $T$ (see also \cite[Theorem~10.17]{csg}).

An anisotropic module can be hyperbolic only if it is zero.
Thus $B=\mathbf Z(B)$, and $B$ is central in $\bar T$ by primitivity.
Now $\bar T=\mathbf C_{\bar T}(B)\subseteq B$ by
\cite[Theorem~3.21]{fgt}. This contradicts $\sigma(1)>1$.
\end{proof}
\begin{proof}[Proof of Theorem A]
If $G$ has Fitting height at most $3$, then $G/F_2$ is nilpotent
and hence $p$-nilpotent for every prime $p$. Thus
Theorem~\ref{thm:criterion} applies to every $\chi\in\Irr(G)$.
\end{proof}

\section{The group of height four}\label{sec:example}
We now construct the group in Theorem~B. Let $P$ be an extraspecial
group of order $3^7$ and exponent $3$. To obtain a primitive
inducing character we want an element $x$ of order $7$ acting
irreducibly on $P/\mathbf Z(P)$. To prove monomiality we shall need a large
$x$-invariant abelian subgroup. We obtain it in a central product of
two copies of $P$, where the diagonal subgroup is abelian.

We shall have $P<P_1<P_2\in\Syl_3(G)$ and $N_1R\in\Syl_7(G)$.
The group $G$ is built successively as
\[
 N_2=N_1\rtimes J,\qquad N_3=N_2\rtimes P_2,\qquad G=N_3\rtimes R.
\]
Here $N_1$ and $J$ are elementary abelian of orders $7^{42}$ and
$19^7$, respectively. The seven direct factors in the description
of $N_2$ below will be permuted cyclically by $R$.

\subsection{The action and the Fitting series}
In $\Gamma=\F_{7^3}^\times$ choose $J_0$ of order $19$ and $\tau$ with $\tau^3=2$.
Since $|\Gamma|=18\cdot19$, we have $o(\tau)=9$,
$\Gamma=J_0\times\langle-\tau\rangle$. We regard $\Gamma$ as a group of scalar maps on $B=(\F_{7^3},+)$.
Put
$s(v)=v^7$ and $t=\tau^6=4$, so that $s\tau s^{-1}=t\tau$.
Then $\tau$ acts irreducibly on $B$ over $\F_7$, $\langle s,t\rangle\cong C_3^2$ and
$\mathbf{C}_{J_0}(s)=1$. Take $N_2=((B\times B)\rtimes J_0)^7$ with $J_0$ acting
by the same scalars on both copies, so $N_1=(B\times B)^7$, $J=J_0^7$.

Let $Z=\mathbf{Z}(P)$ and $V=P/Z$. By Winter~\cite[Theorem~1(a)]{winter},
$\mathbf{C}_{\Aut(P)}(Z)/\operatorname{Inn}(P)\cong Sp(6,3)$, the symplectic group on $V$ for the commutator form.
Take $x\in \mathbf{C}_{\Aut(P)}(Z)$ of order seven. Since
$\operatorname{Inn}(P)$ is a $3$-group and $\ord_7(3)=6$,
$x$ acts irreducibly on $V$.

Form the central product $P_1=P\widetilde P$ by identifying
$\widetilde z$ with $z^{-1}$ for $z\in Z$. Let $x$ act on both copies
of $P$ in the same way. The map $u\mapsto u\widetilde u$ then has
kernel $Z$, so its image is an $x$-invariant abelian subgroup
isomorphic to $V$. Put $P_2=P_1\times A$, where $A\cong V$ as
$\F_3\langle x\rangle$-modules, and identify $A$ with $V$.

The following choice of coordinates on $P_2/P$ will allow us to
identify certain stabilizers in $P_2$ with $P_1$ in the proof of
Proposition~\ref{prop:monomial}.
For $h=u\widetilde v b$ with $u,v\in P$ and $b\in A$, put $d=vZ$.
Identify $P_2/P$ with $V\times V$ by $hP\mapsto(a,b)$, where
$a=d-x(b)$. Thus $d=a+x(b)$.

Index the seven coordinates by $\F_7$. Let $x$ shift $\F_7^7$ by
$(xc)_j=c_{j+1}$. In $\F_7^7\rtimes\langle x\rangle$ write
$(c,k)$ for $(c,x^k)$, with $k\in\F_7$, and put
$R=\{(c,k):\sum_j c_j=k\}$ and $R_0=\{(c,0)\in R\}$.
Here $y=(c,k)$ acts as $x^k$ on $P_2$. With $\mathbf1=(1,\ldots,1)$, for $k\ne0$ we have
$y^7=(k\mathbf1,0)\ne1$ by summing the shifts. In particular,
$|R_0|=7^6$ and $|R|=7^7$. The condition on the sum ensures that
every element of $R$ which shifts the coordinates has a nontrivial
seventh power. This will restrict the characters of $N_1$ that such
an element can fix.

Choose a nonzero linear functional $f\in V^*$ and put $f_j=f\circ x^j$.
The $f_j$ separate points by irreducibility. For $h\in P_2$, $y=(c,k)\in R$
and $n=(n_j)_j\in N_2$ let
\[
 (hnh^{-1})_j=\varphi_j(h)n_j,\quad
 \varphi_j(h)=t^{f_j(a)}s^{f_j(b)},\qquad
 (yny^{-1})_j=\ell_{c_j}n_{j+k},\quad \ell_i(u,v)=(u,v-iu).
\]
Here $s,t$ act on both entries and by conjugation on $J_0$, while
$\ell_i$ fixes $J_0$. The maps $\ell_i$ commute with $s,t$ and satisfy
$\ell_i\ell_j=\ell_{i+j}$. Also
$\varphi_j(xhx^{-1})=\varphi_{j+1}(h)$, so the actions are compatible.
This defines $G$. Since $|P_1|=3^{13}$ and $|A|=3^6$, we obtain
$|G|=3^{19}\cdot7^{49}\cdot19^7$.

We next determine where the hypothesis of Theorem~\ref{thm:criterion}
fails. Put $M=N_1R_0$, $K=M\times P$ and $N=MP_1$.

\begin{lemma}\label{lem:height}
The Fitting series of $G$ is given by
$F_1=K$, $F_2=NJ$, $F_3=N_3R_0$ and $F_4=G$.
In particular, $G/F_2\cong A\rtimes(R/R_0)$.
\end{lemma}
\begin{proof}
The shift and the action of $s$ on $J_0$ give
$\mathbf{C}_{JP_2R}(J)=J\times P_1\times R_0$.
Since $J$ is normal in $JP_2R$ and acts faithfully on $N_1$,
$\mathbf{C}_{JP_2R}(N_1)$ centralizes $J$.
For $ghy\in\mathbf{C}_{JP_2R}(N_1)$, where $g\in J$, $h\in P_2$
and $y=(c,k)\in R$, we therefore have $b=k=0$. Applying $ghy$ to
$(0,v)$ in the $j$th coordinate gives $g_jt^{f_j(a)}=1$. Since
$|J_0|=19$ and $o(t)=3$, this gives $g=1$ and $a=0$. Applying
$ghy$ to $(u,0)$ then gives $c=0$. Thus
$\mathbf{C}_G(N_1)=N_1\times P$.

In $G/N_1$ the image of $J$ is a normal Sylow $19$-subgroup and
its centralizer is the nilpotent group $J\times P_1\times R_0$,
in the natural identification. Hence $\mathbf O_7(G)=N_1R_0$.
Every normal $7'$-subgroup of $G$ centralizes $N_1$, and $P$ is
normal in $G$, so $\mathbf O_{7'}(G)=P$. This proves $F_1=K$.

In $G/K$ the image of $J$ is again a normal abelian Sylow subgroup
and its centralizer is $NJ/K$, which is nilpotent. Thus $F_2=NJ$.
In $G/F_2\cong A\rtimes(R/R_0)$ the normal Sylow $3$-subgroup $A$
is self-centralizing, so $F_3=N_3R_0$. Finally $|G:F_3|=7$.
\end{proof}

In particular, $G/F_2$ has no normal Hall $3'$-subgroup, since such
a subgroup would centralize $A$. Thus the argument in
Theorem~\ref{thm:criterion} that gives the equality of the two
spaces of maps in \eqref{eq:hom} cannot be applied here with $p=3$.

\subsection{Monomiality}
We first prove that all the irreducible characters of $G$ are monomial.
It is convenient to allow an arbitrary subgroup $Q$ of $R$ in place
of $R$. This will also account for the proper normal subgroups of $G$.

\begin{proposition}\label{prop:monomial}
The group $G$ is an $M$-group. Every subgroup of $G'$ and every proper
normal subgroup of $G$ is an $M$-group.
\end{proposition}
\begin{proof}
Every subgroup of $F_3$ is monomial since $F_3/N_1\cong JP_2\times R_0$
is supersolvable (each factor of $J$ is normal). Indeed each subgroup
has an abelian normal subgroup with supersolvable quotient, so
\cite[Theorems~6.22 and 6.23]{isaacs} apply. This includes all subgroups of $G'$.

If $D\normal G$ meets $G-F_3$, then $P_2\subseteq DN_2$.
Indeed, modulo $N_2$ an element of $D-F_3$ acts fixed-point-freely
on $P_2/\boldsymbol{\Phi}(P_2)$, so $[P_2,D]N_2/N_2$ maps onto
this Frattini quotient. As $N_2$ is a $3'$-group, the image of
$P_2$ in $G/D$ is trivial. Now $[J,P_2]=J$ and $[N_1,J]=N_1$
give $N_3\subseteq D$, so $D=N_3(D\cap R)$.

It therefore suffices to prove that $N_3Q$ is monomial for every
$Q\subseteq R$. Taking $Q=R$ gives the assertion for $G$ itself.
We shall use the following observation for $L=J$ and then for $L=N_1$. For $L$ abelian, $L\rtimes X$
is monomial if and only if each $X(\nu)$, $\nu\in\Irr(L)$, is monomial
\cite[Lemma~2.2]{fukushima}. Here $\nu$ extends by $lu\mapsto\nu(l)$
on $L\rtimes X(\nu)$. Gallagher's theorem~\cite[Corollary~6.17]{isaacs}
and Clifford correspondence give the characters over $\nu$ by multiplying
this extension by characters inflated from $X(\nu)$ and inducing.

The stabilizers that arise in these two applications will lead us
back to $P_1Q$ and $P_2Q$. We show first that both are monomial.
Compare \cite[Lemma~2.3]{fukushima}.
For $i=1,2$, characters of $P_iQ$ killing $Z$ inflate from
$(P_i/Z)\rtimes Q$, which is monomial by the preceding observation.
Otherwise take a constituent on the $Q$-invariant abelian subgroup
$E_i$, where $E_1=Z\times\{u\widetilde u:u\in P\}$ and $E_2=E_1\times A$.
Its stabilizer in $P_i$ is $E_i$ since $[E_i,P_i]\subseteq Z$, the
constituent is faithful on $Z$ and $\mathbf{C}_{P_i}(E_i)=E_i$ by the
commutator form. The full stabilizer modulo $E_i$ embeds in $Q$
and hence is a $7$-group. Thus the stabilizer has an abelian normal
subgroup with supersolvable quotient and is monomial. Clifford
correspondence and transitivity of induction give the assertion
for $P_iQ$.

We can now consider the stabilizers in $P_2Q$ of characters of $J$
and in $JP_2Q$ of characters of $N_1$. A stabilizer contained in
$F_3$ is already monomial. Otherwise a Sylow
$7$-subgroup of the stabilizer maps onto $G/F_3$. Since $Q$ is a Sylow
$7$-subgroup of both $P_2Q$ and $JP_2Q$, we may conjugate the character
so that its stabilizer contains $y=(c,k)\in Q$ with $k\ne0$.

Consider first the action on $\Irr(J)$. The principal character has
stabilizer $P_2Q$. For $1_J\ne\beta\in\Irr(J)$ fixed by $y$, all seven
entries coincide. Thus $Q$ fixes $\beta$ and no nonidentity power
of $s$ fixes an entry, since $\mathbf C_{J_0}(s)=1$. As the $f_j$
separate points, we get $b=0$ for every $h\in P_2$ fixing $\beta$.
Hence $(P_2Q)(\beta)=P_1Q$, proving that $JP_2Q$ is monomial.

We turn to $\Irr(N_1)$. The principal character has stabilizer $JP_2Q$,
so let $\lambda\in\Irr(N_1)$ be nonprincipal and fixed by $y$.
Write $W=\Irr(B)$ additively and put $\lambda_j=(w_j,z_j)\in W^2$.
With the dual left action $(\gamma w)(v)=w(\gamma^{-1}v)$ we have,
for $g\in J$ and $h\in P_2$,
\[
 (\lambda^{y^{-1}})_j=(w_{j+k}+c_jz_{j+k},z_{j+k}),\qquad
 (\lambda^{(gh)^{-1}})_j=g_j\varphi_j(h)(w_j,z_j).
\]
Since $y^7=(k\mathbf1,0)$ fixes $\lambda$, we have $kz_j=0$ for
each $j$. Thus $z_j=0$, and the shift now forces all the $w_j$
to be equal to some $w'\ne0$. Fix $0\ne w\in \mathbf{C}_W(s)$, possible since $s$ fixes a line
on $B$. As $\Gamma$ is regular on $W-\{0\}$, conjugating by a
constant tuple in $J$ gives $w'=(-\tau)^m w$ for some integer $m$.
We read $m$ modulo three when it acts on $V$. Then
$sw'=t^m w'$ and $g_jt^{f_j(a+mb)}w'=w'$ for all $j$ exactly when
$g=1$ and $a+mb=0$. Thus
$(JP_2Q)(\lambda)=D_m Q$, where $D_m=\{h\in P_2:d=(x-m)b\}$.
Here the choice of coordinates is useful. Since $x$ acts irreducibly
on $V$ of dimension $6$, $x-m$ is invertible for every $m\in\F_3$.
Thus each $d$ determines a unique $b$, and the $R$-equivariant
projection $P_2\to P_1$ restricts to an isomorphism $D_m\cong P_1$.
Consequently $D_mQ\cong P_1Q$ is monomial. This proves the assertion
for $N_3Q$ and completes the proof.
\end{proof}

\subsection{A primitive inducing character}
In view of Proposition~\ref{prop:monomial}, it remains
to find a nonlinear primitive character inducing irreducibly to $G$.
We shall obtain the same character of $G$ by inducing from two
subgroups of equal order. Clifford correspondence gives irreducibility
when we induce from $N_1\times P$. To obtain a primitive inducing
character we replace $N_1$ by a subgroup $T$ of index $|R|$ and
adjoin $R$. It is the action of $R$ on $P/Z$ that will give primitivity.

\begin{proposition}\label{prop:primitive}
There is a subgroup $H$ of $G$ and a primitive character $\psi\in\Irr(H)$
of degree $27$ such that $\psi^G$ is irreducible.
\end{proposition}
\begin{proof}
Retain the nonzero $s$-fixed character $w\in W$ chosen above.
Take $\lambda_j=(\tau w,w)$ for all $j$. For $c\in\F_7^7$ let
$(\nu_c)_j=(c_jw,0)$. Put $T=\bigcap_c\ker\nu_c$.
Since $R$ permutes the $\nu_c$, it normalizes $T$. For $y=(c,k)\in R$
we have $\lambda^{y^{-1}}=\lambda\nu_c$, so $\lambda_T$ is $R$-invariant.
The $\nu_c$ form a group of order $7^7$ with common kernel $T$.
They are precisely the characters of $N_1/T$ inflated to $N_1$.
Thus $|N_1:T|=7^7=|R|$. Since $c$ determines $k$, the group $R$
permutes the extensions of $\lambda_T$ to $N_1$ regularly.

We claim that $G(\lambda)=N_1\times P$.
If $ghy$ fixes $\lambda$, the second entries give $g=1$, $a=0$.
Since $s(\tau w)=t\tau w$ and $t$ acts as $2$ on $W$, the first
entries give $\tau w=2^{f_j(b)}\tau w+c_jw$ for each $j$.
Now $w$ and $\tau w$ have distinct eigenvalues under $s$, so they are
linearly independent. Thus $c=0$ and $f_j(b)=0$ for every $j$, whence
$b=0$.
It follows that $h\in P$ and $y=1$, proving the claim.

Let $1_Z\ne\zeta\in\Irr(Z)$ and $\alpha\in\Irr(P\vert\zeta)$.
By \cite[Lemma~10.36(b)]{csg}, $\alpha$ is unique and
$\alpha(1)^2=|P:Z|=3^6$. Since $R$ centralizes $Z$, it fixes
$\alpha$. By Clifford correspondence
$\chi=(\lambda\times\alpha)^G\in\Irr(G)$.

Now put $H=(T\times P)\rtimes R$. Since $H\cap M=TR_0$, we have
$HM/M\cong P\rtimes(R/R_0)$. Identify $P$ with $PM/M$ by
$u\mapsto uM$. Let $\widehat\alpha$ be the canonical extension of
$\alpha$ to $HM/M$. We show that
$\widehat\alpha$ is primitive. Otherwise an inducing subgroup $L$
would have index $3$, $9$ or $27$ and would contain a Sylow
$7$-subgroup. Then $|P:P\cap L|=|HM/M:L|$, so $P\cap L$ is proper
and has order greater than $|Z|$. Its image in $P/Z$ is nonzero
and is proper since $\boldsymbol{\Phi}(P)=Z$. This image is invariant
under a Sylow $7$-subgroup of $HM/M$, contrary to the irreducibility
of $x$ on $P/Z$. Compare \cite[Proposition~9]{SS} and
\cite[Lemma~2.1]{fukushima}.

Inflate $\widehat\alpha$ along $H\to HM/M$, $h\mapsto hM$,
and multiply by the linear extension of $\lambda_T$ trivial on $PR$.
Inflation preserves primitivity, as every inducing subgroup contains
the kernel of the induced character. Multiplication by a linear
character also preserves primitivity by the tensor identity. Thus the
resulting character $\psi$ of $H$ is primitive and satisfies
$\psi(vuy)=\lambda(v)\widehat\alpha(uyM)$ for $v\in T$, $u\in P$ and $y\in R$.

Finally, the two inducing characters agree on the intersection of
their groups, since $H\cap N_1P=T\times P$ and
$\psi_{T\times P}=\lambda_T\times\alpha$. The identity double coset
in Mackey's formula therefore gives $[\psi^G,\chi]>0$. Since
$|N_1:T|=|R|$, we have
\[
 \psi^G(1)=27|G:H|=27|G:N_1P|=3^{15}\cdot7^7\cdot19^7=\chi(1),
\]
and hence $\psi^G=\chi$.
\end{proof}

\begin{proof}[Proof of Theorem B]
The group $G$ constructed above has order $3^{19}7^{49}19^7$ and,
by Lemma~\ref{lem:height}, Fitting height $4$. It is an $M$-group by
Proposition~\ref{prop:monomial}. The irreducible character $\psi^G$ of
Proposition~\ref{prop:primitive} is not supermonomial, since $\psi$
is primitive and $\psi(1)=27$.
\end{proof}



\noindent
{\bf Use of AI tools.}
The authors used ChatGPT (OpenAI) to develop and check the proofs, to search the literature
and to draft and revise the manuscript.
The authors take full responsibility for the paper.

\renewcommand{\bibfont}{\small\raggedright}
\setlength{\bibsep}{2pt plus 0.5pt minus 0.5pt}

\end{document}